\documentclass[secnum,leqno]{rims-bessatsu}%%% eqno resets every section 
\usepackage{amssymb, amsmath}%%% option packages
\usepackage{mathrsfs}
\usepackage[all]{xy}
\usepackage{graphicx}
\usepackage{eepic}%%% option packages
\usepackage{epic}%%% option packages

\usepackage{ifpdf}
\ifpdf
\fi
\newtheorem{thm}{Theorem}[section]
\newtheorem{crl}[thm]{Corollary}

\newtheorem{lmm}[thm]{Lemma}

\newtheorem{prp}[thm]{Proposition}

\theoremstyle{definition}
\newtheorem{dfn}[thm]{Definition}
\theoremstyle{remark}
\newtheorem*{rem}{Remark}%%% * means no numbering
\renewcommand{\proofname}{Proof}

\DeclareMathOperator{\Spec}{Spec}

\DeclareMathOperator{\id}{id}

\DeclareMathOperator{\tr}{tr}

\DeclareMathOperator{\End}{End}
\DeclareMathOperator{\Hom}{Hom}

\DeclareMathOperator{\Ext}{Ext}
\DeclareMathOperator{\Rep}{Rep}
\DeclareMathOperator{\Mod}{Mod}

\DeclareMathOperator{\Ker}{Ker}
\DeclareMathOperator{\Coker}{Coker}

\DeclareMathOperator{\Ind}{Ind} 
\DeclareMathOperator{\Res}{Res} 

\DeclareMathOperator{\Sym}{Sym}
\DeclareMathOperator{\Frob}{Frob}
\DeclareMathOperator{\Def}{Def}

\DeclareMathOperator{\Image}{Im}

\newcommand{\bZ}{\mathbb{Z}}
\newcommand{\bQ}{\mathbb{Q}}
\newcommand{\bR}{\mathbb{R}}
\newcommand{\bC}{\mathbb{C}}

\newcommand{\bA}{\mathbb{A}}

\newcommand{\bT}{\mathbb{T}}

\newcommand{\cC}{\mathcal{C}}

\newcommand{\cM}{\mathcal{M}}
\newcommand{\cO}{\mathcal{O}}

\newcommand{\cV}{\mathcal{V}}

\newcommand{\fm}{\mathfrak{m}}
\newcommand{\fp}{\mathfrak{p}}

\newcommand{\iGL}{\mathit{GL}}

\newcommand{\ol}{\overline}
\newcommand{\wh}{\widehat}

\title{Completed cohomology and\\$p$-adic local Langlands correspondences}
\TitleHead{Completed cohomology and $p$-adic local Langlands correspondences}          %optional
\author{Naoki \textsc{Imai}
\footnote{Graduate School of Mathematical Sciences, 
The University of Tokyo, 3-8-1 Komaba, 
Meguro-ku, Tokyo, 153-8914, Japan. 
\newline e-mail: \texttt{naoki@ms.u-tokyo.ac.jp}}}
\AuthorHead{Naoki Imai}         %optional but recommended
\classification{11F70, 11F80}
\keywords{\textit{completed cohomology, Langlands correspondence.}}
\renewcommand{\volyr}{2015}
\VolumeNo{53}          %editors must define this.
\YearNo{2015}           %editors must define this.
\PagesNo{423--442}      %editors must define this.
\communication{Received May 20, 2014. Revised March 19, 2015.}      %editors must define this.
\begin{document}
%
% The text goes here.  
% Be sure to use the appropriate "theorem-like" environment as 
% is the following examples.  Never use plain TeX commands for these, as
% they will cause interference with the styles of other papers. 

\maketitle

%\tableofcontents      %optional
\begin{abstract}      %optional
In this survey paper, 
we explain a local-global compatibility for 
$p$-adic Langlands correspondences 
in the completed cohomology of modular curves after Emerton. 
We also explain its application to the Fontaine--Mazur conjecture 
and a compatibility between the local Langlands correspondence and 
the $p$-adic local Langlands correspondence. 
\end{abstract}

\section*{Introduction}

In recent years Breuil, Colmez, and many others have studied the $p$-adic local
Langlands correspondence, a $p$-adic analogue of the local Langlands
correspondence. Colmez's construction for $\iGL_2(\bQ_p)$ is purely
representation-theoretic and uses $(\varphi,\Gamma)$-modules. Even before
Colmez's general construction, Breuil had predicted that the correspondence
should appear in the completed cohomology of modular curves, obtained by
completing the direct limit of their \'etale cohomology as the level varies
(cf.~\cite[1.1]{Brspcc}). This had been proved when the associated Weil--Deligne
representation is special \cite[Th\'{e}or\`{e}me 5.1.6]{Brspcc}, and for reducible
potentially crystalline representations
\cite[Corollaire 5.7.4]{BrEmordlg}. For more general $p$-adic
representations, Emerton formulated the occurrence of the $p$-adic local
Langlands correspondence in the completed cohomology of modular curves as
$p$-adic local-global compatibility \cite[7.8]{Emlgcconj}, and proved it
under certain technical hypotheses \cite{Emlgc}. This article explains
Emerton's result.

Section~\ref{LangCor} recalls how the global Langlands correspondence for
$\iGL_2$ over $\bQ$ is realized in the \'etale cohomology of modular curves,
and how it is compatible with the local Langlands correspondence. For an
account of the global and local correspondences, we refer the reader,
for example, to \cite{YoAutGal}. Section~\ref{gLLC} describes a variant of the local
correspondence, the generic local Langlands correspondence. It behaves
better in $p$-adic families than the usual local correspondence, a property
that plays an important role in the proof of $p$-adic local-global
compatibility. Section~\ref{pLC} reviews the $p$-adic local Langlands
correspondence and its deformation-theoretic version. For details of the
$p$-adic correspondence, we refer the reader to \cite{BerplL} or \cite{NakapLC}.
Section~\ref{compcoh} introduces the completed cohomology of modular curves
and studies its properties. In Section~\ref{gpclaim} we state the main
theorem on $p$-adic local-global compatibility. Section~\ref{gLLCfam}
explains Emerton and Helm's characterization of the generic local
Langlands correspondence in families. Section~\ref{gpLCfam} states a
generalization of $p$-adic local-global compatibility to families. Passing
to families is an important step in proving compatibility. In
Section~\ref{gpproof} we outline the proof of the generalization stated in
the preceding section. In Section~\ref{applic} we apply $p$-adic local-global
compatibility to prove, under certain technical hypotheses, the
Fontaine--Mazur conjecture and the compatibility of the $p$-adic local
Langlands correspondence with the local Langlands correspondence.
Section~\ref{recpr} briefly discusses recent developments.
Appendix~\ref{aprep} explains some of the representation-theoretic
terminology used in the article.

\section{The Langlands correspondence}\label{LangCor}

We first recall the realization of the global Langlands correspondence for
$\iGL_2$ over $\bQ$ in the \'etale cohomology of modular curves. We put
$\widehat{\bZ}=\varprojlim_n\bZ/n\bZ$ and
$\bA_{\mathrm f}=\widehat{\bZ}\otimes_{\bZ}\bQ$.
For a sufficiently small open subgroup $K_{\mathrm f}$ of
$\iGL_2(\widehat{\bZ})$, we write $Y(K_{\mathrm f})$ for the modular curve
over $\bQ$ with $K_{\mathrm f}$-level structure. We denote its universal elliptic
curve by $f\colon E_{K_{\mathrm f}}\to Y(K_{\mathrm f})$.
We fix a prime $p$. For an integer $k\geq 2$, we consider the \'etale
local system $\cV_k=\Sym^{k-2}R^1f_*\bZ_p$ of $\bZ_p$-modules. 
For a natural number $i$, we put 
\[
H_{\mathrm{par}}^i (Y(K_{\mathrm{f}})_{\overline{\bQ}} ,
\cV_k )
= \Image \Bigl(
H_{\mathrm{c}}^i (Y(K_{\mathrm{f}})_{\overline{\bQ}} ,
\cV_k ) \to
H^i (Y(K_{\mathrm{f}})_{\overline{\bQ}} ,
\cV_k ) \Bigr), 
\]
and call it the parabolic \'etale cohomology. 
We put
\[
H_{\mathrm{par}}^1 ( \cV_k ) =
\varinjlim_{K_{\mathrm{f}}}
H_{\mathrm{par}}^1 (Y(K_{\mathrm{f}})_{\overline{\bQ}} ,
\cV_k ).
\]
For a field $F$, we denote its absolute Galois group by $G_F$.
Since $Y(K_{\mathrm f})$ is defined over $\bQ$, the group $G_{\bQ}$ acts on 
$H^1_{\mathrm{par}}(\cV_k)$. The level structures also give a natural
action of $\iGL_2(\bA_{\mathrm f})$ on $H^1_{\mathrm{par}}(\cV_k)_{\bQ_p}$. We use Carayol's
action \cite{CarHil}, twisted by $g\mapsto(g^t)^{-1}$ (cf.~\cite[\S2]{Emlgc}).

For each prime $\ell$, we write $\lvert\,\cdot\,\rvert_\ell$ for the
$\ell$-adic absolute value on $\bQ_\ell$, normalized by
$\lvert\ell\rvert_\ell=\ell^{-1}$. At the infinite place of $\bQ$,
we use $\lvert\,\cdot\,\rvert_\infty$ for the usual absolute value on $\bR$.
We put $\bA=\bA_{\mathrm f}\times\bR$ and define
$\lvert\,\cdot\,\rvert\colon\bA^\times\to\bR^\times$ to be the product
$\prod_v\lvert\,\cdot\,\rvert_v$ over all places $v$ of $\bQ$.
For a normalized cuspidal newform $f$ of weight $k$, we write
$\Pi(f)^{\mathrm u}$ for its unitary automorphic representation as defined in
\cite[3.2, 3.6]{BumpAFR} and put
$\Pi(f)=\Pi(f)^{\mathrm u}\otimes\lvert\,\cdot\,\rvert^{(2-k)/2}$.
We fix an isomorphism $\iota\colon\ol{\bQ}_p\simeq\bC$.

\begin{thm}[cf.~{\cite[\S4]{LaMell}}]\label{glLC}
	There is an isomorphism
	\[
	H_{\mathrm{par}}^1 ( \cV_k )_{\overline{\bQ}_p}
	\simeq \bigoplus_f V_f \otimes_{\overline{\bQ}_p}
	\pi (f)
	\]
	of $G_{\bQ}\times\iGL_2(\bA_{\mathrm f})$-representations.
	Here $f$ runs over the normalized cuspidal newforms of weight $k$,
	$V_f$ is the $p$-adic representation of $G_{\bQ}$ attached to $f$, and
	$\pi(f)$ is the smooth $\ol{\bQ}_p$-representation of $\iGL_2(\bA_{\mathrm f})$
	obtained from the finite part of $\Pi(f)$ via $\iota$. Under the global
	Langlands correspondence for $\iGL_2$ over $\bQ$, $V_f$ corresponds to
	$\Pi(f)\otimes\lvert\,\cdot\,\rvert^{-1/2}$.
\end{thm}

We next explain how Theorem~\ref{glLC} is related to the local Langlands
correspondence for $\iGL_2$. For a local field $F$, we write $W_F$ for
its Weil group. For every prime $\ell$, we denote by
\begin{align*}
	\pi_\ell^{\mathrm{WD}}\colon
	&\left\{\begin{gathered}
		\text{isomorphism classes of two-dimensional Frobenius-semisimple}\\
		\text{Weil--Deligne representations of $W_{\bQ_\ell}$ over $\ol{\bQ}_p$}
	\end{gathered}\right\}\\
	&\longrightarrow
	\left\{\begin{gathered}
		\text{isomorphism classes of irreducible smooth}\\
		\text{representations of $\iGL_2(\bQ_\ell)$ over $\ol{\bQ}_p$}
	\end{gathered}\right\}
\end{align*}
the local Langlands correspondence in Tate's normalization
(cf.~\cite[(3.2.5)]{DelGL2}). One advantage of this normalization is that
if a Weil--Deligne representation $V$ is defined over a finite extension
$E$ of $\bQ_p$, then $\pi_\ell^{\mathrm{WD}}(V)$ can also be defined over $E$.

For $\ell\ne p$, isomorphism classes of Weil--Deligne representations of
$W_{\bQ_\ell}$ over $\ol{\bQ}_p$ correspond to isomorphism classes of
continuous representations of $W_{\bQ_\ell}$ over $\ol{\bQ}_p$.
Thus $\pi_\ell^{\mathrm{WD}}$ induces the local Langlands correspondence
for continuous representations
\begin{align*}
	\pi_\ell\colon
	&\left\{\begin{gathered}
		\text{isomorphism classes of two-dimensional Frobenius-semisimple}\\
		\text{continuous representations of $W_{\bQ_\ell}$ over $\ol{\bQ}_p$}
	\end{gathered}\right\}\\
	&\longrightarrow
	\left\{\begin{gathered}
		\text{isomorphism classes of irreducible smooth}\\
		\text{representations of $\iGL_2(\bQ_\ell)$ over $\ol{\bQ}_p$}
	\end{gathered}\right\}.
\end{align*}

We write $\pi(f)$ in Theorem~\ref{glLC} as a restricted tensor product
$\bigotimes'_\ell\pi_\ell(f)$. Carayol \cite[Th\'{e}or\`{e}me (A)]{CarHil}
proved that, for each prime $\ell\ne p$, the Frobenius semisimplification of
$V_f|_{W_{\bQ_\ell}}$ corresponds to $\pi_\ell(f)$ under $\pi_\ell$.
At $p$, the Frobenius semisimplification of the Weil--Deligne representation 
attached to $V_f|_{G_{\bQ_p}}$ corresponds to $\pi_p(f)$ under
$\pi_p^{\mathrm{WD}}$. Scholl \cite[Theorem 1.2.4.(ii)]{SchMotmod} proved
this when $p$ is prime to the level and $p \geq k$, and Saito \cite[Theorem]{SaiMp}
proved it in general. These statements express the compatibility of the
global Langlands correspondence with the local Langlands correspondence.

At the place $p$, passing from a $p$-adic representation to its associated
Weil--Deligne representation loses some information. The $p$-adic
local-global compatibility considered in this article expresses compatibility
with the global Langlands correspondence while retaining the full $p$-adic
representation.

\section{The generic local Langlands correspondence}\label{gLLC}

In this section we explain the generic local Langlands correspondence, a
variant of the local Langlands correspondence.

We first define generic representations in the slightly more general setting
needed later. We fix a finite set $\Sigma_0$ of primes. We put
$G_{\Sigma_0}=\prod_{\ell\in\Sigma_0}\iGL_2(\bQ_\ell)$ and set
\begin{align*}
	P_{\Sigma_0}
	&= \Biggl\{
	\begin{pmatrix}
		a & b \\
		0 & 1
	\end{pmatrix}
	\in G_{\Sigma_0} \Biggm|
	a \in \prod_{\ell \in \Sigma_0} \bQ_{\ell}^{\times}, \
	b \in \prod_{\ell \in \Sigma_0} \bQ_{\ell}
	\Biggr\}, \\
	N_{\Sigma_0}
	&= \Biggl\{
	\begin{pmatrix}
		1 & b \\
		0 & 1
	\end{pmatrix}
	\in G_{\Sigma_0} \Biggm|
	b \in \prod_{\ell \in \Sigma_0} \bQ_{\ell}
	\Biggr\}.
\end{align*}

We assume that $p\notin\Sigma_0$. Let $k$ be a finite field of characteristic
$p$. We choose an algebraic extension $\widetilde{k}$ of $k$ containing all
$\ell^n$-th roots of unity for every $n \geq 1$ and $\ell\in\Sigma_0$.
For each such $\ell$, we choose an additive character
$\psi_\ell\colon\bQ_\ell\to W(\widetilde{k})^\times$ with
$\Ker\psi_\ell=\bZ_\ell$. We write $\psi_{\Sigma_0}$ for the character of
$N_{\Sigma_0}$ determined by $(\psi_\ell)_{\ell\in\Sigma_0}$. For a
topological group $\Gamma$ and a commutative ring $A$, we write
$\Rep_A(\Gamma)$ for the category of smooth representations of $\Gamma$ over $A$.

Let $\widetilde{A}$ be a $W(\widetilde{k})$-algebra.
For $\widetilde V\in\Rep_{\widetilde A}(P_{\Sigma_0})$, we denote by
$\widetilde V_{\psi_{\Sigma_0}}$ the largest quotient of $\widetilde V$ on
which $N_{\Sigma_0}$ acts by $\psi_{\Sigma_0}$. The assignment
$\widetilde V\mapsto\widetilde V_{\psi_{\Sigma_0}}$ defines a functor
\[
\Phi_{\widetilde{A}} \colon \Rep_{\widetilde{A}} (P_{\Sigma_0}) \to
\widetilde{A} \mathchar`-\Mod.
\]

\begin{prp}\label{Phides}
	For each $W(k)$-algebra $A$ there is a functor 
	\[
	\Phi_A\colon\Rep_A(P_{\Sigma_0})\longrightarrow A\text{-}\Mod
	\]
	such that, for every $V\in\Rep_A(P_{\Sigma_0})$,
	\[
	\Phi_A (V) \otimes_{W(k)} W(\widetilde{k})
	\simeq
	\Phi_{A \otimes_{W(k)} W(\widetilde{k}) }
	(V \otimes_{W(k)} W(\widetilde{k}) ).
	\]
\end{prp}
\begin{proof}
	This follows from \cite[Proposition 3.1.4]{EHllcfam}.
\end{proof}

Let $K$ be a field with a $W(k)$-algebra structure. We write $\Phi_K$ for
the functor of Proposition~\ref{Phides}.

\begin{dfn}\label{gendef}
	An absolutely irreducible smooth admissible representation $V$ of
	$G_{\Sigma_0}$ over $K$ is generic if $\Phi_K(V)\ne 0$.
\end{dfn}

\begin{rem}
	By \cite[Theorem 3.1.15]{EHllcfam}, one may equivalently require
	$\dim_K\Phi_K(V)=1$ in place of $\Phi_K(V)\ne 0$ in Definition~\ref{gendef}.
\end{rem}

For a smooth representation $V$ of $G_{\Sigma_0}$ over $K$, we write
$\mathrm{soc}(V)$ for the sum of all its irreducible subrepresentations.

\begin{dfn}
	A smooth representation $V$ of $G_{\Sigma_0}$ over $K$ is
	essentially absolutely irreducible and generic if it satisfies the
	following conditions.
	\begin{enumerate}
		\item $\mathrm{soc}(V)$ is absolutely irreducible and generic.
		\item $\Phi_K\bigl(V/\mathrm{soc}(V)\bigr)=0$.
		\item $V$ is the sum of its finite-length subrepresentations.
	\end{enumerate}
\end{dfn}

For a prime $\ell$, we regard $\lvert\,\cdot\,\rvert_\ell$ as a character
of $W_{\bQ_\ell}$ by local class field theory and write $B_{\{\ell \}}$
for the upper triangular Borel subgroup of $\iGL_2(\bQ_\ell)$. We normalize
the local reciprocity isomorphism so that a uniformizer maps to a lift of
geometric Frobenius.

We first consider the case $\ell\ne p$. Let $V_\ell$ be a two-dimensional
continuous representation of $W_{\bQ_\ell}$ over $\ol{\bQ}_p$.
We write $V_\ell^{\textrm{F-ss}}$ for the Frobenius semisimplification of $V_\ell$.
If $V_\ell^{\textrm{F-ss}} \simeq \chi \oplus \chi\lvert\,\cdot\,\rvert_\ell^{-1}$ for a continuous
character $\chi\colon W_{\bQ_\ell}\to\ol{\bQ}_p^\times$, we put 
$\pi'_\ell(V_\ell)=\Ind_{B_{\{\ell\}}}^{\iGL_2(\bQ_\ell)}
\bigl(\chi\lvert\,\cdot\,\rvert_\ell\otimes
\chi\lvert\,\cdot\,\rvert_\ell^{-1}\bigr)$. 
Otherwise, we put $\pi'_\ell(V_\ell)=\pi_\ell(V_\ell^{\textrm{F-ss}})$. Then
$\pi'_\ell(V_\ell)$ is essentially absolutely irreducible and generic.
The correspondence defined by $\pi'_\ell$ is called the generic
	local Langlands correspondence. 

Similarly, we consider a two-dimensional Weil--Deligne representation
$V_p$ of $W_{\bQ_p}$ over $\ol{\bQ}_p$.
We write $V_p^{\textrm{F-ss}}$ for the Frobenius semisimplification of $V_p$.
If
$V_p^{\textrm{F-ss}} \simeq \chi \oplus \chi\lvert\,\cdot\,\rvert_p^{-1}$ as Weil--Deligne
representations for a smooth character
$\chi\colon W_{\bQ_p}\to\ol{\bQ}_p^\times$, we put 
$\pi'_p(V_p)=\Ind_{B_{\{p\}}}^{\iGL_2(\bQ_p)}
\bigl(\chi\lvert\,\cdot\,\rvert_p\otimes
\chi\lvert\,\cdot\,\rvert_p^{-1}\bigr)$.
Otherwise, we put $\pi'_p(V_p)=\pi_p^{\mathrm{WD}}(V_p^{\textrm{F-ss}})$. The correspondence
defined by $\pi'_p$ is also called the generic local Langlands
correspondence.

\section{The $p$-adic local Langlands correspondence}\label{pLC}

Let $E$ be a finite extension of $\bQ_p$. We write $\cO$ for its ring of
integers and $k$ for the residue field of $\cO$. We choose a uniformizer
$\varpi$ of $\cO$. We denote by $\epsilon\colon G_{\bQ_p}\to\cO^\times$ the
$p$-adic cyclotomic character and put $G=\iGL_2(\bQ_p)$.
We write $B$ for the $p$-adic local Langlands correspondence, which
attaches a Banach representation of $G$ over $E$ to a two-dimensional
continuous representation of $G_{\bQ_p}$
over $E$. We normalize the correspondence so that, for such a
representation $V_E$, the central character of $B(V_E)$ corresponds to
$\det(V_E)\epsilon$ by local class field theory. This is the normalization
described in \cite[\S3]{Emlgc}. It is obtained from the normalization in
\cite{ColGL2phi} by twisting by the $p$-adic cyclotomic character.

The following result plays an important role in the application to the
Fontaine--Mazur conjecture.

\begin{thm}[{\cite[Th\'{e}or\`{e}me VI.6.18]{ColGL2phi}}]\label{lalgex}
	Let $V_E$ be a two-dimensional continuous de Rham representation of
	$G_{\bQ_p}$ over $E$. If the Hodge--Tate weights of $V_E$ are distinct,
	then $B(V_E)$ contains a nonzero locally algebraic vector for the action
	of $G$.
\end{thm}

We write $\ol{\epsilon}\colon G_{\bQ_p}\to k^\times$ for the mod $p$ cyclotomic
character. Let $\ol{\rho}_0$ be a two-dimensional representation of
$G_{\bQ_p}$ over $k$. We assume that for every $k$-valued character
$\chi$ of $G_{\bQ_p}$ we have
\[
\overline{\rho}_0 \not\simeq
\begin{pmatrix}
	1 & * \\
	0 & \overline{\epsilon}
\end{pmatrix}
\otimes \chi.
\]
We write $\ol{\pi}_0$ for the smooth admissible representation of $G$ over $k$
corresponding to $\ol{\rho}_0$ under the mod $p$ Langlands correspondence.

We write $\mathrm{Comp}(\cO)$ for the category of complete Noetherian local
$\cO$-algebras whose residue fields are finite extensions of $k$. For
$A\in\mathrm{Comp}(\cO)$, we denote its maximal ideal by $\fm_A$.
A category in which every morphism is an isomorphism is called a
groupoid. We denote the category of groupoids by $(\mathrm{Groupoids})$.

\begin{dfn}
	We define a functor $\Def(\ol{\rho}_0)\colon\mathrm{Comp}(\cO)\to
	(\mathrm{Groupoids})$ as follows. For $A\in\mathrm{Comp}(\cO)$, an object
	of $\Def(\ol{\rho}_0)(A)$ is a pair $(\rho,\xi)$ consisting of a
	continuous representation $\rho$ of $G_{\bQ_p}$ on a free $A$-module of
	rank two and a $G_{\bQ_p}$-equivariant $A/\fm_A$-linear isomorphism
	$\xi\colon\rho/\fm_A\rho\xrightarrow{\sim}\ol{\rho}_0\otimes_k A/\fm_A$.
	A morphism from $(\rho,\xi)$ to $(\rho',\xi')$ is a
	$G_{\bQ_p}$-equivariant $A$-linear isomorphism
	$\rho\xrightarrow{\sim}\rho'$ compatible with $\xi$ and $\xi'$.
\end{dfn}

\begin{dfn}\label{ortho}
	Let $A\in\mathrm{Comp}(\cO)$. An $A$-module $X$ is
	orthonormalizable if it is complete and separated for the
	$\fm_A$-adic topology and $X/\fm_A^iX$ is free over $A/\fm_A^i$ for
	every positive integer $i$.
\end{dfn}

\begin{dfn}
	Let $A\in\mathrm{Comp}(\cO)$. A representation $\pi$ of $G$ over $A$ is
	admissible if $\pi/\fm_A^i\pi$ is a smooth admissible
	representation of $G$ over $A/\fm_A^i$ for every positive integer $i$.
\end{dfn}

\begin{dfn}
	We define a functor $\Def(\ol{\pi}_0)\colon\mathrm{Comp}(\cO)\to
	(\mathrm{Groupoids})$ as follows. For $A\in\mathrm{Comp}(\cO)$, an object
	of $\Def(\ol{\pi}_0)(A)$ is a pair $(\pi,\xi)$ consisting of an
	orthonormalizable admissible representation $\pi$ of $G$ over $A$
	(cf.~Definition~\ref{ortho}) and a $G$-equivariant $A/\fm_A$-linear
	isomorphism $\xi\colon\pi/\fm_A\pi\xrightarrow{\sim}
	\ol{\pi}_0\otimes_k A/\fm_A$. A morphism from $(\pi,\xi)$ to
	$(\pi',\xi')$ is a $G$-equivariant $A$-linear isomorphism
	$\pi\xrightarrow{\sim}\pi'$ compatible with $\xi$ and $\xi'$.
\end{dfn}

Colmez's Montr\'{e}al functor gives a natural transformation
(cf.~\cite[(2.2)]{KisdefGGL})
\[
\mathrm{MF} \colon \Def (\ol{\pi}_0 )
\longrightarrow \Def (\ol{\rho}_0 ).
\]

\begin{dfn}
	We define a functor $\Def^*(\ol{\pi}_0)\colon\mathrm{Comp}(\cO)\to
	(\mathrm{Groupoids})$ as follows. For $A\in\mathrm{Comp}(\cO)$,
	$\Def^*(\ol{\pi}_0)(A)$ is the full subcategory of $\Def(\ol{\pi}_0)(A)$
	on the objects $(\pi,\xi)$ for which the central character of $\pi$ equals
	$\det(\mathrm{MF}(\pi))\epsilon$. Here we use local class field theory
	to regard $\det(\mathrm{MF}(\pi))\epsilon$ as a character of $\bQ_p^\times$.
\end{dfn}

For $p>2$ we obtain an equivalence of functors
\begin{equation}\label{MFdefeq}
	\mathrm{MF} \colon \Def^* (\ol{\pi}_0 )
	\xrightarrow{\sim} \Def (\ol{\rho}_0 ).
\end{equation}
This follows from \cite[Theorem 3.3.13]{Emlgc} and the results on the
Zariski density in $\Def(\ol{\rho}_0)$ of the points corresponding to
crystalline representations (see \cite[Corollary 1.11]{KisdefGGL}
and the comment following \cite[Theorem 1.1]{Bocdef3}).

\section{Completed cohomology}\label{compcoh}

We put $\widehat{\bZ}^{p}=\prod_{\ell\ne p}\bZ_\ell$. Let $K^p$ be a
sufficiently small open subgroup of $\iGL_2(\widehat{\bZ}^{p})$, and let
$s$ be a positive integer. In degree $i$, we set
\begin{align*}
	H^i ( K^p )_{\cO / \varpi^s \cO}
	&= \varinjlim_{K_p \subset \iGL_2 (\bZ_p )}
	H^i (Y(K^p K_p )_{\overline{\bQ}} , \cO /\varpi^s \cO ) , \\
	\widehat{H}^i ( K^p )_{\cO}
	&= \varprojlim_{s}
	H^i (K^p)_{\cO / \varpi^s \cO} , \\
	\widehat{H}^i_E
	&= \varinjlim_{K^p \subset \iGL_2 (\widehat{\bZ}^p )}
	\widehat{H}^i ( K^p )_{\cO} \otimes_{\cO} E.
\end{align*}
We denote by $\widehat H^i_{E,\mathrm{lalg}}$ and
$\widehat H^i_{E,\mathrm{lan}}$ the spaces of locally algebraic and
locally analytic vectors, respectively, for the action of $G$ on
$\widehat H^i_E$.

Let $W$ be an irreducible finite-dimensional algebraic representation of
$\iGL_2$ over $\bQ_p$. For each sufficiently small open subgroup
$K_{\mathrm f}$ of $\iGL_2(\widehat{\bZ})$, we write $\cV_W$ for the
\'etale local system on $Y(K_{\mathrm f})$ with coefficients in $\bQ_p$
attached to $W$. In degree $i$, we put
\begin{align*}
	H^i ( \cV_W ) &=
	\varinjlim_{K_{\mathrm{f}}}
	H^i (Y(K_{\mathrm{f}})_{\overline{\bQ}} ,
	\cV_W ) , \\
	H^i ( \cV_W )_E &= H^i ( \cV_W ) \otimes_{\bQ_p} E.
\end{align*}
We write $\widehat H^i_{E,W\text{-}\mathrm{lalg}}$ for the space of locally
$W$-algebraic vectors in $\widehat H^i_E$ for the action of $G$.
We use $\mathfrak{gl}_2$ for the Lie algebra of $\iGL_2$. We then have the
following result.

\begin{prp}[{\cite[Corollary 2.2.18]{Emsyseigen}}]\label{exspec}
	There is a $\iGL_2(\bA_{\mathrm f})$-equivariant spectral sequence
	\[
	E_2^{i,j} =
	\Ext_{\mathfrak{gl}_2}^i (W^{\vee},\widehat{H}^j_{E,\mathrm{lan}})
	\Longrightarrow
	H^{i+j} (\cV_W)_E.
	\]
\end{prp}

The following terms on its $E_2$-page vanish.

\begin{lmm}[{\cite[Corollary 4.3.2]{Emsyseigen}}]\label{Evan}
	If $i\ne 0,3$, then
	$\Ext_{\mathfrak{gl}_2}^i(W^\vee,\widehat H^0_{E,\mathrm{lan}})=0$.
\end{lmm}

We use these two results to prove the following proposition.

\begin{prp}\label{Hlalg}
	There is an isomorphism of $G_{\bQ}\times\iGL_2(\bA_{\mathrm f})$-representations
	\[
	\bigoplus_{k \geq 2,\, n \in \bZ} H^1(\cV_k)_E \otimes
	(\Sym^{k-2} E^2)^{\vee} \otimes E(n) \xrightarrow{\sim}
	\widehat{H}^1_{E,\mathrm{lalg}}.
	\]
	Here $G_{\bQ}$ acts on the Tate twist $E(1)$ by the $p$-adic cyclotomic
	character, and $\iGL_2(\bA_{\mathrm f})$ acts through
	\[
	\mathit{GL}_2 (\bA_{\mathrm{f}}) \xrightarrow{\det}
	\bA_{\mathrm{f}}^{\times} \to
	\bA_{\mathrm{f}}^{\times}/\bQ_{>0} \simeq
	\wh{\bZ}^{\times} \to \bZ_p^{\times}.
	\]
\end{prp}
\begin{proof}
	Proposition~\ref{exspec} and Lemma~\ref{Evan} give an isomorphism
	\[
	H^1 (\cV_W)_E \xrightarrow{\sim}
	\Hom_{\mathfrak{gl}_2} (W^{\vee},\widehat{H}^1_{E,\mathrm{lan}}).
	\]
	By \cite[Proposition 4.2.4]{Emlocan} we then have an isomorphism
	\[
	H^1 (\cV_W)_E \otimes_{\bQ_p} W^{\vee}
	\xrightarrow{\sim}
	\widehat{H}^1_{E,W^{\vee} \mathchar`-\mathrm{lalg}}.
	\]
	The assertion follows since every irreducible finite-dimensional algebraic
	representation of $\iGL_2$ over $\bQ_p$ is isomorphic to
	$(\Sym^{k-2}\bQ_p^2)\otimes\det^n$ for some $k\geq 2$ and $n\in\bZ$.
\end{proof}

\section{$p$-adic local-global compatibility}\label{gpclaim}

Let $\rho\colon G_{\bQ}\to\iGL(V)$ be an odd, irreducible, two-dimensional
continuous representation over $E$, unramified at all but finitely many
places. We choose a $G_{\bQ}$-stable lattice in $V$ and denote by
$\ol{\rho}\colon G_{\bQ}\to\iGL(\ol V)$ the semisimplification
of its reduction modulo $\varpi$. The isomorphism class of $\ol{\rho}$
is independent of the choice of lattice in $V$. We make the following
assumptions.
\begin{enumerate}
	\item $p>2$.
	\item $\ol{\rho}|_{G_{\bQ(\zeta_p)}}$ is absolutely irreducible.
	\item For every $k$-valued character $\chi$ of $G_{\bQ_p}$,
	\[
	\overline{\rho}|_{G_{\bQ_p}} \not\simeq
	\begin{pmatrix}
		1 & * \\
		0 & 1
	\end{pmatrix}
	\otimes \chi, \quad
	\overline{\rho}|_{G_{\bQ_p}} \not\simeq
	\begin{pmatrix}
		1 & * \\
		0 & \overline{\epsilon}
	\end{pmatrix}
	\otimes \chi.
	\]
\end{enumerate}

Under these hypotheses the global Langlands correspondence is compatible
with the $p$-adic local Langlands correspondence in the following sense.

\begin{thm}\label{gpcomp}
	There is an isomorphism of $\iGL_2(\bA_{\mathrm f})$-representations
	\begin{equation*}
		B(V|_{G_{\bQ_p}}) \otimes {\bigotimes_{\ell \neq p}}'
		\pi_{\ell}' (V|_{W_{\bQ_{\ell}}} )
		\xrightarrow{\sim} \Hom_{G_{\bQ}} (V, \widehat{H}^1_E).
	\end{equation*}
\end{thm}

\section{The generic local Langlands correspondence in families}\label{gLLCfam}

Emerton and Helm \cite{EHllcfam} characterized the generic local Langlands
correspondence in $p$-adic families by several conditions.
We state their theorem in the form needed here.

We put $G_{\Sigma_0}=\prod_{\ell\in\Sigma_0}\iGL_2(\bQ_\ell)$.
For a prime ideal $\fp$ of $A\in\mathrm{Comp}(\cO)$ and an $A$-module
$X$, we put
\[
X[\fp] =\{ x \in X \mid ax=0 \
\textrm{for all} \ a \in \fp \},
\]
and write $\kappa(\fp)$ for the residue field of $A$ at $\fp$.

\begin{thm}\label{gllcf}
	Let $A\in\mathrm{Comp}(\cO)$ be reduced and flat over $\cO$. Suppose
	that for each $\ell\in\Sigma_0$ we are given a continuous representation
	$\rho_\ell\colon G_{\bQ_\ell}\to\iGL_2(A)$. Up to isomorphism, there is
	at most one smooth coadmissible representation $X$ of $G_{\Sigma_0}$
	over $A$ (cf.~Definition~\ref{coadm}) satisfying the following conditions.
	\begin{enumerate}
		\item $X$ is cotorsion-free (cf.~Definition~\ref{cotor}).
		\item $(X/\varpi X)[\fm]$ is essentially absolutely irreducible and
		generic, where $\fm$ is the maximal ideal of $A$.
		\item There is a Zariski-dense set $\Pi$ of closed points of
		$\Spec A[1/p]$ such that for every $\fp\in\Pi$ there is an isomorphism
		of $G_{\Sigma_0}$-representations
		\[
		X[\fp ] \otimes_{\cO} E \xrightarrow{\sim}
		\bigotimes_{\ell \in \Sigma_0} \pi_{\ell}' (\rho_{\ell,\fp} ),
		\]
		where $\rho_{\ell,\fp}=\rho_\ell\otimes_A\kappa(\fp)$.
	\end{enumerate}
\end{thm}
\begin{proof}
	This follows from the dual version of
	\cite[Theorem 6.2.1, Proposition 6.3.14]{EHllcfam}.
\end{proof}

\begin{dfn}
	When $X$ as in Theorem~\ref{gllcf} exists, we say that $X$ corresponds
	to $\{\rho_\ell\}_{\ell\in\Sigma_0}$ under the generic local Langlands
	correspondence in families.
\end{dfn}

\section{$p$-adic local-global compatibility in families}\label{gpLCfam}

We put $\Sigma=\Sigma_0\cup\{p\}$, choosing $\Sigma_0$ so that $\ol{\rho}$
is unramified outside $\Sigma$. We set 
$K_0^\Sigma=\prod_{\ell\notin\Sigma}\iGL_2(\bZ_\ell)$.

Let $K_p$ and $K_{\Sigma_0}$ be compact open subgroups of $G$ and
$G_{\Sigma_0}$, respectively. For each prime $\ell\notin\Sigma$,
we consider the Hecke operators $T_\ell$ and $S_\ell$ on
$H^1(Y(K_pK_{\Sigma_0}K_0^\Sigma)_{\ol{\bQ}},E)$. We put
\[
\bT \bigl( K_p K_{\Sigma_0} K_0^{\Sigma} \bigr) =
\cO [T_{\ell} , S_{\ell}]_{\ell \notin \Sigma}
\subset
\End \Bigl(
H^1 \bigl( Y(K_p K_{\Sigma_0} K_0^{\Sigma})_{\overline{\bQ}} , E
\bigr) \Bigr),
\]
and give $\bT(K_pK_{\Sigma_0}K_0^\Sigma)$ its $p$-adic topology.
We put 
\[
\bT (K_{\Sigma_0} ) =
\varprojlim_{K_p \subset G}
\bT \bigl( K_p K_{\Sigma_0} K_0^{\Sigma} \bigr)
\]
and equip it 
with the inverse limit topology. 
Then $\bT(K_{\Sigma_0})$ is equal to the 
topological $\cO$-subalgebra of $\End(\wh H^1(K_{\Sigma_0}K_0^\Sigma)_{\cO})$ 
topologically generated by 
the Hecke operators 
$\{T_\ell,S_\ell\mid\ell\notin\Sigma\}$ on 
$\wh H^1(K_{\Sigma_0}K_0^\Sigma)_{\cO}$. 

\begin{dfn}
	We say that $K_{\Sigma_0}$ is an allowable level for $\ol{\rho}$
	if $\bT(K_{\Sigma_0})$ has a maximal ideal $\fm$ with residue field $k$
	such that, for $\ell\notin\Sigma$,
	\[
	\tr \bigl( \overline{\rho}  (\mathrm{Frob}_{\ell}) \bigr)
	= T_{\ell} \mod \fm , \quad
	\det \bigl( \overline{\rho}
	(\mathrm{Frob}_{\ell}) \bigr) =\ell S_{\ell} \mod \fm.
	\]
	In this case $\ol{\rho}$ determines $\fm$ uniquely. We write
	$\bT(K_{\Sigma_0})_{\ol{\rho}}$ for the localization of
	$\bT(K_{\Sigma_0})$ at $\fm$.
\end{dfn}

\begin{rem}
	Since $\ol{\rho}$ is absolutely irreducible and odd, Serre's conjecture
	(cf.~\cite{KWSconjI}, \cite{KWSconjII}, \cite{TaSconj}) implies that
	every sufficiently small $K_{\Sigma_0}$ is an allowable level for
	$\ol{\rho}$.
\end{rem}

For allowable levels $K_{\Sigma_0}\subset K'_{\Sigma_0}\subset G_{\Sigma_0}$
for $\ol{\rho}$, there is a natural map
$\bT(K_{\Sigma_0})_{\ol{\rho}}\to\bT(K'_{\Sigma_0})_{\ol{\rho}}$. 
We put
\[
\bT_{\overline{\rho},\Sigma} =
\varprojlim_{K_{\Sigma_0}} \bT (K_{\Sigma_0} )_{\overline{\rho}},
\]
where $K_{\Sigma_0}$ runs over the allowable levels for $\ol{\rho}$.
The ring $\bT_{\ol{\rho},\Sigma}$ is local, and we again denote its
maximal ideal by $\fm$. For each prime $\ell\notin\Sigma$, we also write
$T_\ell$ for the element of $\bT_{\ol{\rho},\Sigma}$ whose projection to
every $\bT(K_{\Sigma_0})_{\ol{\rho}}$ is $T_\ell$.

\begin{prp}
	There is a unique deformation $\rho_\Sigma^{\mathrm m}$ of $\ol{\rho}$
	to $\bT_{\ol{\rho},\Sigma}$ that is unramified outside $\Sigma$ and satisfies 
	\[
	\tr \bigl( \rho_{\Sigma}^{\mathrm{m}} (\mathrm{Frob}_{\ell}) \bigr)
	= T_{\ell} , \quad
	\det \bigl( \rho_{\Sigma}^{\mathrm{m}}
	(\Frob_{\ell}) \bigr) =\ell S_{\ell} 
	\]
	for every $\ell\notin\Sigma$. 
\end{prp}
\begin{proof}
	Uniqueness follows from Chebotarev's density theorem and \cite[Th\'{e}or\`{e}me 1]{CarFmod}. Existence follows from
	\cite[Th\'{e}or\`{e}me 3]{CarFmod} by passage to the inverse limit.
\end{proof}

\begin{dfn}
	Let $A\in\mathrm{Comp}(\cO)$ and let $\Gamma$ be a topological group.
	For an $A$-module $V$ and a smooth coadmissible representation $X$ of
	$\Gamma$ over $A$, we put
	\[
	V \stackrel{\curlywedge}{\otimes}_A X =
	\varinjlim_H V \wh{\otimes}_A X^H,
	\]
	where $H$ runs over the open subgroups of $\Gamma$ and
	$V\wh{\otimes}_A X^H$ denotes the $\varpi$-adic completion of
	$V\otimes_A X^H$.
\end{dfn}

By \eqref{MFdefeq} there exists $\pi_\Sigma^{\mathrm m}$ such that
$\mathrm{MF}(\pi_\Sigma^{\mathrm m})=\rho_\Sigma^{\mathrm m}|_{G_{\bQ_p}}$.
We put
\begin{align*}
	H^1 (K_{\Sigma_0})_{\cO/\varpi^s \cO, \ol{\rho}} &=
	\bT (K_{\Sigma_0} )_{\overline{\rho}}
	\otimes_{\bT (K_{\Sigma_0} )}
	H^1 (K_{\Sigma_0} K_0^{\Sigma})_{\cO/\varpi^s \cO} , \\
	\wh{H}^1 (K_{\Sigma_0})_{\cO, \ol{\rho}} &=
	\varprojlim_s
	H^1 (K_{\Sigma_0})_{\cO/\varpi^s \cO, \ol{\rho}} , \\
	\wh{H}^1_{\cO,\ol{\rho},\Sigma} &=
	\varinjlim_{K_{\Sigma_0} \subset G_{\Sigma_0}}
	\wh{H}^1 (K_{\Sigma_0})_{\cO, \ol{\rho}}.
\end{align*}
Further, we put
\[
\pi_{\Sigma_0} (\rho_{\Sigma}^{\mathrm{m}}) =
\Hom_{\bT_{\ol{\rho},\Sigma} [G_{\bQ} \times G],\mathrm{cont}}
\bigl( \rho_{\Sigma}^{\mathrm{m}} \otimes_{\bT_{\ol{\rho},\Sigma}}
\pi_{\Sigma}^{\mathrm{m}},
\wh{H}^1_{\cO,\ol{\rho},\Sigma} \bigr), 
\]
where $\mathrm{cont}$ means continuous homomorphisms. 
We now consider the natural evaluation map of
$\bT_{\ol{\rho},\Sigma}[G_{\bQ}\times G\times G_{\Sigma_0}]$-modules
\[
\mathrm{ev}_{\pi_{\Sigma_0} (\rho_{\Sigma}^{\mathrm{m}})} \colon
\rho_{\Sigma}^{\mathrm{m}} \otimes_{\bT_{\ol{\rho},\Sigma}}
\pi_{\Sigma}^{\mathrm{m}}
\stackrel{\curlywedge}{\otimes}_{\bT_{\ol{\rho},\Sigma}}
\pi_{\Sigma_0} (\rho_{\Sigma}^{\mathrm{m}})
\to \wh{H}^1_{\cO,\ol{\rho},\Sigma}.
\]

\begin{thm}\label{gpfam}
	Suppose that $\End_{G_{\bQ_p}}(\ol V)=k$. Then
	$\mathrm{ev}_{\pi_{\Sigma_0}(\rho_\Sigma^{\mathrm m})}$ is an isomorphism.
\end{thm}

Using this theorem to study $\pi_{\Sigma_0}(\rho_\Sigma^{\mathrm m})$ gives
the following corollary. For a proof, we refer the reader to
\cite[Theorem 6.4.11]{Emlgc}.

\begin{crl}
	Suppose that $\End_{G_{\bQ_p}}(\ol V)=k$. Then
	$\pi_{\Sigma_0}(\rho_\Sigma^{\mathrm m})$ corresponds to
	$\{\rho_\Sigma^{\mathrm m}|_{G_{\bQ_\ell}}\}_{\ell\in\Sigma_0}$ under the
	generic local Langlands correspondence in families.
\end{crl}

To prove Theorem~\ref{gpcomp}, we take $\Sigma_0$ so that $\rho$ is unramified outside $\Sigma$. 
When $\End_{G_{\bQ_p}}(\ol V)=k$, we can prove Theorem~\ref{gpcomp} 
by specializing the isomorphism  $\mathrm{ev}_{\pi_{\Sigma_0}(\rho_\Sigma^{\mathrm m})}$. 
When $\End_{G_{\bQ_p}}(\ol V)\ne k$,
Theorem~\ref{gpfam} has only been proved in a weaker form
(cf.~\cite[Theorem 6.4.20]{Emlgc}), which suffices for the application
to Theorem~\ref{gpcomp}. For simplicity we treat only the case
$\End_{G_{\bQ_p}}(\ol V)=k$.

\section{Outline of the proof}\label{gpproof}

We outline the proof of Theorem~\ref{gpfam}. Throughout this section we
assume that $\End_{G_{\bQ_p}}(\ol V)=k$. We begin with a general lemma.

\begin{lmm}[{\cite[Lemma C.46]{Emlgc}}]\label{injeq}
	Let $A\in\mathrm{Comp}(\cO)$, and let $\Gamma$ be a topological group which contains a profinite open subgroup whose pro-order is prime to $p$. 
	Let $X$ be an orthonormalizable $A$-module, $Y$ a smooth coadmissible
	representation of $\Gamma$ over $A$, and $W$ an $A$-module flat over
	$\cO$. For a homomorphism of $A$-modules
	$f\colon X\stackrel{\curlywedge}{\otimes}_A Y\to W$, the following
	conditions are equivalent.
	\begin{enumerate}
		\item $f$ is injective and $\Coker f$ is torsion-free over $\cO$.
		\item The map induced by $f$,
		\[
		(X/\fm_A X) \otimes_{A/\fm_A} (Y/ \varpi Y)[\fm_A ] \to
		(W/ \varpi W)[\fm_A ],
		\]
		is injective.
	\end{enumerate}
\end{lmm}

This lemma gives the following proposition.

\begin{prp}\label{prp:evinj}
	The evaluation map $\mathrm{ev}_{\pi_{\Sigma_0}(\rho_\Sigma^{\mathrm m})}$
	is injective, and its cokernel is torsion free over $\cO$. 
\end{prp}
\begin{proof}
	For simplicity, we consider the case in which $\ol{\rho}|_{G_{\bQ_p}}$ is
	absolutely irreducible. We put
	\[
	H^1_{k,\ol{\rho},\Sigma} =
	\varinjlim_{K_{\Sigma_0} \subset G_{\Sigma_0}}
	H^1 (K_{\Sigma_0})_{k, \ol{\rho}}.
	\]
	We write $\ol{\pi}$ for the smooth admissible representation of $G$ over $k$
	corresponding to $\ol{\rho}|_{G_{\bQ_p}}$ under the mod $p$
	Langlands correspondence. 
	By Lemma~\ref{injeq} it suffices to prove that the evaluation map
	\begin{equation}\label{rhopiev}
		\ol{\rho} \otimes_k \ol{\pi} \otimes_k
		\Hom_{k[G_{\bQ} \times G]} \bigl(
		\ol{\rho} \otimes_k \ol{\pi},
		H^1_{k,\ol{\rho},\Sigma} [\fm] \bigr) \to
		H^1_{k,\ol{\rho},\Sigma} [\fm]
	\end{equation}
	is injective. Since $\ol{\rho}$ is absolutely irreducible, the evaluation map
	\[
	\ol{\rho} \otimes_k
	\Hom_{k[G_{\bQ}]} \bigl(
	\ol{\rho} ,
	H^1_{k,\ol{\rho},\Sigma} [\fm] \bigr) \to
	H^1_{k,\ol{\rho},\Sigma} [\fm]
	\]
	is injective. Thus to prove the injectivity of \eqref{rhopiev} it suffices
	to prove that the evaluation map
	\begin{equation}\label{piev}
		\ol{\pi} \otimes_k
		\Hom_{k[G_{\bQ} \times G]} \bigl(
		\ol{\rho} \otimes_k \ol{\pi},
		H^1_{k,\ol{\rho},\Sigma} [\fm] \bigr) \to
		\Hom_{k[G_{\bQ}]} \bigl(
		\ol{\rho} ,
		H^1_{k,\ol{\rho},\Sigma} [\fm] \bigr)
	\end{equation}
	is injective. Since $\ol V|_{G_{\bQ_p}}$ is absolutely irreducible,
	$\ol{\pi}$ is also absolutely irreducible. If \eqref{piev} were not
	injective, there would therefore be a nonzero element
	\[
	f \in \Hom_{k[G_{\bQ} \times G]} \bigl(
	\ol{\rho} \otimes_k \ol{\pi},
	H^1_{k,\ol{\rho},\Sigma} [\fm] \bigr)
	\]
	such that \eqref{piev} vanishes on $\ol{\pi}\otimes_k kf$. By the
	definition of the evaluation map \eqref{piev}, this would imply $f=0$.
	Thus \eqref{piev} is injective.
\end{proof}

It remains to prove that
$\mathrm{ev}_{\pi_{\Sigma_0}(\rho_\Sigma^{\mathrm m})}$ is surjective.
We prepare several lemmas for this purpose.

\begin{lmm}\label{Hinj}
	For a compact open subgroup $K_p$ of $G$ and a sufficiently small open
	subgroup $K_{\Sigma_0}$ of $G_{\Sigma_0}$, the smooth $K_p$-representation 
	$H^1(K_{\Sigma_0})_{\cO/\varpi^s\cO,\ol{\rho}}$ over $\cO/\varpi^s\cO$ is injective.
\end{lmm}
\begin{proof}
	Let $M$ be a smooth representation of $K_p$ on a finitely generated
	$\cO/\varpi^s\cO$-module. We define its Pontryagin dual by
	$M^\vee=\Hom_{\cO/\varpi^s\cO}(M,\cO/\varpi^s\cO)$. For an open normal
	subgroup $K'_p$ of $K_p$, we write $\cM^\vee$ for the \'etale local
	system on $Y(K'_pK_{\Sigma_0}K_0^\Sigma)$ obtained from $M^\vee$. Then
	\begin{equation}\label{McM}
		\Hom_{K_p} (M, H^1 (K_{\Sigma_0} K_0^{\Sigma})_{\cO/\varpi^s \cO})
		\simeq
		\varinjlim_{K'_p} H^1
		(Y(K_p' K_{\Sigma_0} K_0^{\Sigma})_{\ol{\bQ}}, \cM^{\vee} )^{K_p}.
	\end{equation}
	The Hochschild--Serre spectral sequence gives an exact sequence
	\begin{equation}\label{HSspec}
		\begin{split}
			0 &\to
			\varinjlim_{K_p'} H^1 \bigl( K_p /K'_p , H^0
			(Y(K'_p K_{\Sigma_0} K_0^{\Sigma})_{\ol{\bQ}}, \cM^{\vee} ) \bigr) \\
			&\to
			H^1 (Y(K_p K_{\Sigma_0} K_0^{\Sigma})_{\ol{\bQ}}, \cM^{\vee} )
			\to
			\varinjlim_{K'_p} H^1
			(Y(K_p' K_{\Sigma_0} K_0^{\Sigma})_{\ol{\bQ}}, \cM^{\vee} )^{K_p}\\ 
			&\to
			\varinjlim_{K_p'} H^2 \bigl( K_p /K'_p , H^0
			(Y(K'_p K_{\Sigma_0} K_0^{\Sigma})_{\ol{\bQ}}, \cM^{\vee} ) \bigr).
		\end{split}
	\end{equation}
Localizing \eqref{McM} and
	\eqref{HSspec} at the maximal ideal $\fm$ corresponding to $\ol{\rho}$, 
we obtain
	\[
	H^1 (Y(K_p K_{\Sigma_0} K_0^{\Sigma})_{\ol{\bQ}}, \cM^{\vee}
	)_{\ol{\rho}}
	\xrightarrow{\sim}
	\Hom_{K_p} (M, H^1 (K_{\Sigma_0})_{\cO/\varpi^s \cO, \ol{\rho}}), 
	\]
since the contributions from degree-zero cohomology vanish by the absolute irreducibility of $\ol{\rho}$.  
	We now take a short exact sequence of $K_p$-representations on finitely
	generated $\cO/\varpi^s\cO$-modules
	\[
	0 \to M_1 \to M_2 \to M_3 \to 0
	\]
	and write
	\[
	0 \to \cM_3^{\vee} \to \cM_2^{\vee} \to \cM_1^{\vee} \to 0
	\]
	for the sequence of \'etale local systems attached to their Pontryagin
	duals. It suffices to show that the sequence
	\begin{align*}
		0 \to
		H^1 (Y(K_p K_{\Sigma_0} K_0^{\Sigma})_{\ol{\bQ}},
		\cM_3^{\vee} )_{\ol{\rho}}
		&\to
		H^1 (Y(K_p K_{\Sigma_0} K_0^{\Sigma})_{\ol{\bQ}},
		\cM_2^{\vee} )_{\ol{\rho}} \\
		&\to
		H^1 (Y(K_p K_{\Sigma_0} K_0^{\Sigma})_{\ol{\bQ}},
		\cM_1^{\vee} )_{\ol{\rho}}
		\to 0
	\end{align*}
	is exact. This follows because the degree-zero cohomology vanishes after
	localization at the maximal ideal $\fm$ corresponding to $\ol{\rho}$.
\end{proof}

For a topological group $\Gamma$ and a topological ring $A$, we write
$\cC(\Gamma,A)$ for the space of continuous functions from $\Gamma$ to
$A$. We view it as a representation of $\Gamma$ via
$(\gamma f)(\gamma')=f(\gamma^{-1}\gamma')$ for $f\in\cC(\Gamma,A)$ and
$\gamma,\gamma'\in\Gamma$.

\begin{lmm}\label{Hcontif}
	Let $K_p$ be an open pro-$p$ subgroup of $G$, and let $K_{\Sigma_0}$ be a
	sufficiently small open subgroup of $G_{\Sigma_0}$. Then for some
	natural number $r$ there is an isomorphism of $K_p$-representations
	$\wh H^1(K_{\Sigma_0})_{\cO,\ol{\rho}}\simeq\cC(K_p,\cO)^r$.
\end{lmm}
\begin{proof}
	It suffices to show that for some natural number $r$ there is an
	isomorphism of $K_p$-representations
	\begin{equation}\label{Hcfs}
		H^1 (K_{\Sigma_0})_{\cO/\varpi^s \cO,\ol{\rho}} \simeq
		\cC (K_p ,\cO/\varpi^s \cO)^r.
	\end{equation}
	Since $H^1(K_{\Sigma_0})_{\cO/\varpi^s\cO,\ol{\rho}}$ is smooth and
	admissible, we may take Pontryagin duals. To prove \eqref{Hcfs} it
	suffices to show that
	$(H^1(K_{\Sigma_0})_{\cO/\varpi^s\cO,\ol{\rho}})^\vee$ is free over
	$(\cO/\varpi^s\cO)[[K_p]]$. This follows from Lemma~\ref{Hinj} and the
	fact that $(\cO/\varpi^s\cO)[[K_p]]$ is a local ring.
\end{proof}

We put $\wh H^1(K_{\Sigma_0})_{E,\ol{\rho}} = \wh{H}^1 (K_{\Sigma_0})_{\cO, \ol{\rho}} \otimes_{\cO} E$. 
For a continuous representation $X$ of $\iGL_2(\bZ_p)$ over $E$, we write
$X_{\iGL_2(\bZ_p)\text{-}\mathrm{alg}}$ for the space of vectors on
which $\iGL_2(\bZ_p)$ acts algebraically.

\begin{lmm}\label{algden}
Let $K_{\Sigma_0}\subset G_{\Sigma_0}$ be an allowable level. 
Then the vector space 
$\bigl(\wh H^1(K_{\Sigma_0})_{E,\ol{\rho}}\bigr)_{\iGL_2(\bZ_p)\text{-}\mathrm{alg}}$ 
is dense in 
$\wh H^1(K_{\Sigma_0})_{E,\ol{\rho}}$. 
\end{lmm}
\begin{proof}
	By Lemma~\ref{Hcontif}, there is a natural number $r$ such that, as a
	representation of $\iGL_2(\bZ_p)$, the space
	$\wh H^1(K_{\Sigma_0})_{E,\ol{\rho}}$ is a topological direct summand
	of $\cC(\iGL_2(\bZ_p),E)^r$.
	The Mahler expansion (cf.~\cite[Th\'{e}or\`{e}me I.2.3]{Colfv}) shows that
	polynomials are dense in $\cC(\iGL_2(\bZ_p),E)$, which proves the
	assertion.
\end{proof}

\begin{dfn}
	Let $\fp$ be a closed point of $\Spec\bT_{\ol{\rho},\Sigma}[1/p]$.
	We call $\fp$ classical if the homomorphism 
	\[
 \bT_{\ol{\rho},\Sigma} [1/p] \to \kappa (\fp) 
	\]
corresponding to $\fp$ 
is determined by the Hecke eigenvalues of a cuspidal eigenform
of weight at least two, up to twisting by an integral power
of $\lvert\det\rvert$. 
\end{dfn}

We write $\cC$ for the set of classical closed points of
$\Spec\bT_{\ol{\rho},\Sigma}[1/p]$ whose associated Galois
representations are crystalline at $p$.

\begin{prp}\label{Hcrden}
Let $K_{\Sigma_0}\subset G_{\Sigma_0}$ be an allowable level. Then the subspace
	$\bigoplus_{\fp\in\cC}\wh H^1(K_{\Sigma_0})_{E,\ol{\rho}}[\fp]_{\mathrm{lalg}}$
	is dense in $\wh H^1(K_{\Sigma_0})_{E,\ol{\rho}}$.
\end{prp}
\begin{proof}
	Proposition~\ref{Hlalg} and local-global compatibility at level prime to
	$p$ \cite[Theorem]{SaiMp} give
	\[
	E[G] \bigl( \wh H^1(K_{\Sigma_0})_{E,\ol{\rho}}
	\bigr)_{\iGL_2 (\bZ_p) \mathchar`-\mathrm{alg}}
	= \bigoplus_{\fp \in \cC}
	\wh H^1(K_{\Sigma_0})_{E,\ol{\rho}} [\fp]_{\mathrm{lalg}}.
	\]
	The assertion follows from this equality and Lemma~\ref{algden}.
\end{proof}

We introduce one more representation-theoretic definition.

\begin{dfn}
	Let $A\in\mathrm{Comp}(\cO)$. A representation $X$ of $G$ over $A$ is
	called $\varpi$-adically admissible if it satisfies the following
	conditions.
	\begin{enumerate}
		\item $X$ is $\varpi$-adically complete and separated.
		\item The $\cO$-torsion submodule $X[\varpi^\infty]$ is killed by
		$\varpi^i$ for some positive integer $i$.
		\item For every positive integer $i$, $X/\varpi^iX$ is a smooth
		representation of $G$. For each $\bar x\in X/\varpi^iX$, there is a
		positive integer $j$ such that $\fm_A^j\bar x=0$.
		\item $(X/\varpi X)[\fm_A]$ is a smooth admissible representation of
		$G$ over $A/\fm_A$.
	\end{enumerate}
\end{dfn}

We use the following general fact about representations.

\begin{lmm}[{\cite[Proposition 3.1.3]{Emlgc}}]\label{imcl}
	Let $A\in\mathrm{Comp}(\cO)$ and $f\colon X_1\to X_2$ be a homomorphism
	of $A[G]$-modules between $\varpi$-adically admissible representations of
	$G$ over $A$. Then the induced homomorphism of $(A\otimes_{\cO}E)[G]$-modules
	\[
	f \otimes \id_E \colon X_1 \otimes_{\cO} E \to X_2 \otimes_{\cO} E
	\]
	has closed image.
\end{lmm}

\begin{prp}[cf.~{\cite[proof of Theorem 6.4.7]{Emlgc}}]
The map	$\mathrm{ev}_{\pi_{\Sigma_0}(\rho_\Sigma^{\mathrm m})}$ is surjective.
\end{prp}
\begin{proof}
	At each allowable level $K_{\Sigma_0}$, we write
	$\mathrm{ev}(K_{\Sigma_0})_{\pi_{\Sigma_0}(\rho_\Sigma^{\mathrm m})}$
	for the evaluation map at level $K_{\Sigma_0}$.
	Using the explicit description of the $p$-adic local Langlands
correspondence for crystalline representations (cf.~\cite{BeBrpotcr}),
one can show that the image of 
$\mathrm{ev}(K_{\Sigma_0})_{\pi_{\Sigma_0}(\rho_\Sigma^{\mathrm m})} \otimes_{\cO} E$
contains 
	$\bigoplus_{\fp\in\cC}\wh H^1(K_{\Sigma_0})_{E,\ol{\rho}}[\fp]_{\mathrm{lalg}}$. 
Using Lemma~\ref{imcl}, we can show that the image is closed, so the map is surjective by Proposition~\ref{Hcrden}. 
Passing to the inductive limit over $K_{\Sigma_0}$, 
we see that $\mathrm{ev}_{\pi_{\Sigma_0}(\rho_\Sigma^{\mathrm m})} \otimes_{\cO} E$ is also surjective. 
Then the surjectivity of $\mathrm{ev}_{\pi_{\Sigma_0}(\rho_\Sigma^{\mathrm m})}$ follows from Proposition \ref{prp:evinj}. 
\end{proof}

\section{Applications}\label{applic}

We conclude the discussion of local-global compatibility with two
applications.

\begin{thm}[Fontaine--Mazur conjecture]\label{FMconj}
	Let $V$ be an odd, irreducible, two-dimensional continuous representation
	of $G_{\bQ}$ over $E$, unramified at all but finitely many places and
	satisfying the hypotheses of Section~\ref{gpclaim}. Suppose further that
	$V|_{G_{\bQ_p}}$ is de Rham with distinct Hodge--Tate weights. Then $V$ is
	a twist by a character of the Galois representation attached to a cuspidal
	newform of weight at least two.
\end{thm}
\begin{proof}
	Theorem~\ref{gpcomp} gives an injective homomorphism of $G$-representations
	\begin{equation}\label{BVHinj}
		B(V|_{G_{\bQ_p}}) \hookrightarrow \Hom_{G_{\bQ}} (V, \widehat{H}^1_E).
	\end{equation}
	Taking locally algebraic vectors in \eqref{BVHinj} and applying
	Theorem~\ref{lalgex}, we obtain
	\[
	\Hom_{G_{\bQ}} (V, \widehat{H}^1_{E,\mathrm{lalg}}) \neq 0.
	\]
	The assertion now follows from Proposition~\ref{Hlalg}.
\end{proof}

\begin{thm}\label{compllc}
	Let $V_E$ be a two-dimensional continuous de Rham representation of
	$G_{\bQ_p}$ over $E$, and let $V_E^{\mathrm{WD}}$ be its associated
	Weil--Deligne representation. We write $a,b$ for the Hodge--Tate weights of
	$V_E$ and assume $a<b$. Then there is an isomorphism of
	$\iGL_2(\bQ_p)$-representations
	\[
	B(V_E )_{\mathrm{lalg}} \xrightarrow{\sim}
	\pi_p' (V_E^{\mathrm{WD}}) \otimes
	(\Sym^{b-a-1} E^2 ) \otimes {\det}^{a+1}.
	\]
\end{thm}
\begin{proof}
We outline the proof in the case $p>2$. Colmez \cite[Th\'{e}or\`{e}me VI.6.50]{ColGL2phi} proved the
	theorem when $V_E^{\mathrm{WD}}$ is reducible, so we treat the case in
	which $V_E^{\mathrm{WD}}$ is irreducible. By twisting by a power of the
	cyclotomic character, we may assume $b=0$. We put $k=1-a$.
	
	After twisting $V_E$ by an unramified character and replacing $E$ by a
	finite extension, we can find a cuspidal newform $f$ of weight $k$
	with the following properties.
	\begin{enumerate}
		\item The $p$-component of the automorphic representation $\Pi(f)$
		attached to $f$, regarded as a representation over $\ol{\bQ}_p$ via
		$\iota\colon\ol{\bQ}_p\simeq\bC$, is isomorphic to
		$\pi'_p(V_E^{\mathrm{WD}})$.
		\item The Galois representation $V_f$ attached to $f$ satisfies the
		hypotheses on $\ol{\rho}$ in Section~\ref{gpclaim}.
	\end{enumerate}
	By \cite[Th\'{e}or\`{e}me VI.6.42]{ColGL2phi}, $B(V_E)_{\mathrm{lalg}}$ depends
	only on $V_E^{\mathrm{WD}}$ and the Hodge--Tate weights $a,b$ of $V_E$.
	It therefore suffices to prove the theorem for $V_E=V_f|_{G_{\bQ_p}}$.
	
	We write $N$ for the conductor of $\Pi(f)$ and put
	\[
	K_1^p (N) = \Biggl\{
	\begin{pmatrix}
		a & b \\
		c & d
	\end{pmatrix}
	\in \prod_{\ell \neq p} \iGL_2 (\bZ_{\ell} ) \Biggm|
	c \equiv 0 \mod N , \ d \equiv 1 \mod N
	\Biggr\}.
	\]
	Applying Theorem~\ref{gpcomp} to $V_f$ gives
	\begin{equation}\label{BpiH}
		B(V_E ) \otimes {\bigotimes_{\ell \neq p}}'
		\pi_{\ell}' (V_f |_{W_{\bQ_{\ell}}} )
		\xrightarrow{\sim} \Hom_{G_{\bQ}} (V_f , \widehat{H}^1_E).
	\end{equation}
	Taking locally algebraic vectors in \eqref{BpiH} and then
	$K_1^p(N)$-invariants, we obtain 
	\begin{equation*}
		B(V_E)_{\mathrm{lalg}} \simeq
		\pi'_p
		( V_E^{\mathrm{WD}} ) \otimes
		(\Sym^{k-2} E^2 ) \otimes {{\det}^{2-k}}
	\end{equation*}
from Proposition~\ref{Hlalg}. 
\end{proof}

\section{Recent developments}\label{recpr}

Research on completed cohomology and the $p$-adic local Langlands
correspondence has continued since \cite{Emlgc}. We briefly discuss a few
developments closely related to \cite{Emlgc}. Some technical hypotheses are
omitted here. For the precise statements, we refer the reader to
the papers cited below.

Lubin--Tate spaces give a local analogue of modular curves and extend it
to higher dimensions. Their completed cohomology is expected
to realize the $p$-adic local Langlands correspondence, which has yet to be
constructed in general. Using \cite{Emlgc}, Chojecki \cite{ChoLTan} proved
that the $p$-adic local Langlands correspondence appears in the completed
cohomology of the Lubin--Tate space for $\iGL_2(\bQ_p)$ for residually absolutely irreducible representations obtained by restricting a two-dimensional 
pro-modular $p$-adic representation of $G_{\bQ}$ to $G_{\bQ_p}$.

Using methods similar to those of \cite{Emlgc}, Chojecki and Sorensen
\cite{ChSoStU2} described the completed cohomology of the arithmetic
varieties attached to definite unitary groups in two variables split at
$p$, in terms of the $p$-adic local Langlands correspondence and the local
Langlands correspondence. These arithmetic varieties are zero-dimensional,
so their completed cohomology may be viewed as a space of functions.

The Breuil--Schneider conjecture arises naturally when one seeks to
generalize the $p$-adic local Langlands correspondence. We give a rough
account of the conjecture. For details, we refer the reader to
\cite[Conjecture 4.3]{BrScpLF}.

Let $F$ be a $p$-adic field. We assume that $E$ contains the Galois
closure of $F$ over $\bQ_p$. Let $n$ be a positive integer and $X$ an
$n$-dimensional Frobenius-semisimple Weil--Deligne representation of $W_F$
over $E$. We write $\pi$ for the smooth representation of $\iGL_n(F)$
corresponding to $X$ under the generic local Langlands correspondence for
$\iGL_n(F)$. For each $1\leq j\leq n$ and each $\bQ_p$-algebra embedding
$\tau\colon F\hookrightarrow E$, we fix an integer $i_{j,\tau}$, with
$i_{1,\tau}<\cdots<i_{n,\tau}$ for every $\tau$.
To integers $a<b$ one associates the irreducible algebraic representation
$(\Sym^{b-a-1}E^2)\otimes\det^{a+1}$ of $\iGL_2(E)$
(cf.~Theorem~\ref{compllc}). Generalizing this construction, one can
associate to the tuple $\{i_{j,\tau}\}_{j,\tau}$ an irreducible
algebraic representation $\xi$ of $(\Res_{F/\bQ_p}\iGL_{n,F}) \otimes_{\bQ_p}E$.
By restriction, we regard $\xi$ as a representation of $\iGL_n(F)$.
The conjecture asserts that the following conditions are equivalent.
\begin{enumerate}
	\renewcommand{\labelenumi}{(\arabic{enumi})}
	\item There is a de Rham representation $V_E$ of $G_F$ over $E$ whose associated 
	Weil--Deligne representation has Frobenius semisimplification isomorphic to $X$ and whose Hodge--Tate weights
	are $\{i_{j,\tau}\}_{j,\tau}$.
	\item There is a $\iGL_n(F)$-invariant norm on $\pi\otimes_E\xi$.
\end{enumerate}

Hu \cite{HuNinv} proved $(2)\Rightarrow(1)$ in general. For $\iGL_2(\bQ_p)$,
$(1)\Rightarrow(2)$ follows by restricting the norm on $B(V_E)$ via
the isomorphism in Theorem~\ref{compllc}. Once $(1)\Rightarrow(2)$ is
known, completing the representation $\pi\otimes_E\xi$ attached to a
de Rham representation with respect to an invariant norm gives a candidate
for the corresponding Banach representation under the $p$-adic local
Langlands correspondence. The norm need not be unique, so choosing it is
a separate problem.

Sorensen \cite{SoBSind} proved $(1)\Rightarrow(2)$ when the associated
Weil--Deligne representation is indecomposable. In fact, he proved the
following more general result.

\begin{thm}
	Let $H$ be a connected reductive algebraic group over $\bQ_p$, let
	$\pi$ be an irreducible smooth essentially square-integrable
	representation of $H(\bQ_p)$ over $\ol{\bQ}_p$, and let $\xi$ be an
	irreducible algebraic representation of $H_{\ol{\bQ}_p}$. We regard $\xi$
	as a representation of $H(\bQ_p)$ by restriction. Then
	$\pi\otimes_{\ol{\bQ}_p}\xi$ admits an $H(\bQ_p)$-invariant norm if and
	only if its central character takes values in $\cO_{\ol{\bQ}_p}^{\times}$.
\end{thm}

This theorem is a statement purely about representations of algebraic
groups. Galois representations no longer appear. The proof first reduces
to the case in which $H$ satisfies certain conditions. It then globalizes
the data of $\pi$ and $\xi$ to cuspidal automorphic representations and
relates the space of automorphic representations to a complete space of
functions. This function space can be viewed as the completed cohomology
of a zero-dimensional arithmetic variety.

For a fixed central character there are only countably many cuspidal
automorphic representations, so the same argument cannot apply to all
principal series representations of $\iGL_n(F)$. In \cite{CEGGPS},
Taylor--Wiles--Kisin patching is applied to cohomology with torsion
coefficients to construct a large complete space. By embedding
$\pi\otimes_E\xi$ in that space, the authors prove $(1)\Rightarrow(2)$
for potentially crystalline representations under several strong hypotheses.

\setcounter{section}{0}
\renewcommand{\thesection}{\Alph{section}}

\section{Representation-theoretic terminology}\label{aprep}

Let $A$ be a commutative ring and $\Gamma$ a topological group.

\begin{dfn}
	Suppose that $\Gamma$ acts $A$-linearly on an $A$-module $X$. We call
	$X$ a smooth representation if every $x\in X$ is fixed by some
	open subgroup of $\Gamma$.
\end{dfn}

\begin{dfn}
	A smooth admissible representation of $\Gamma$ over $A$ is a
	smooth representation $X$ of $\Gamma$ over $A$ such that, for every
	open subgroup $H$ of $\Gamma$, the $H$-invariants $X^H$ form a finitely
	generated $A$-module.
\end{dfn}

Let $p$ be a prime and $E$ a finite extension of $\bQ_p$. We denote its
ring of integers by $\cO$ and the residue field of $\cO$ by $k$. We choose
a uniformizer $\varpi$ of $\cO$. We assume that $A$ is a complete
Noetherian local $\cO$-algebra with residue field a finite extension of
$k$, and we write $\fm_A$ for its maximal ideal.

\begin{dfn}
	An $A$-module $X$ is torsion-free if multiplication by $a$ on
	$X$ is injective for every non-zero-divisor $a$ of $A$.
\end{dfn}

\begin{dfn}
	Let $X$ be a smooth representation of $\Gamma$ over $A$ that is
	torsion-free over $\cO$. We define an action of $\Gamma$ on
	$\Hom_{\cO}(X,\cO)$ by
	\[
	(\gamma \phi)(x)=\phi (\gamma^{-1} x)
	\]
	for $\phi\in\Hom_{\cO}(X,\cO)$, $\gamma\in\Gamma$, and $x\in X$. We put
	\[
	\widetilde{X} = \bigl\{
	\phi \in \Hom_{\cO} (X,\cO) \bigm|
	\text{$\phi$ is fixed by an open subgroup of $\Gamma$}
	\bigr\}.
	\]
	The induced representation of $\Gamma$ on $\widetilde X$ is called the
	smooth contragredient of $X$.
\end{dfn}

\begin{dfn}\label{cotor}
	Let $X$ be a smooth representation of $\Gamma$ over $A$ that is
	torsion-free over $\cO$. We call $X$ cotorsion-free if
	$\widetilde X$ is a torsion-free $A$-module.
\end{dfn}

\begin{dfn}
	An $A$-module $X$ is cofinitely generated if it satisfies the
	following conditions.
	\begin{enumerate}
		\item $X$ is $\varpi$-adically complete and separated.
		\item $X$ is torsion-free over $\cO$.
		\item $X$ is a continuous $A$-module when $X$ has the $\varpi$-adic
		topology and $A$ has the $\fm_A$-adic topology.
		\item $(X/\varpi X)[\fm_A]$ is finite-dimensional over $k$.
	\end{enumerate}
\end{dfn}

\begin{dfn}\label{coadm}
	Let $X$ be a smooth representation of $\Gamma$ over $A$ that is
	torsion-free over $\cO$. We call $X$ smooth coadmissible if
	$X^H$ is cofinitely generated for every open subgroup $H$ of $\Gamma$.
\end{dfn}

The following proposition gives conditions under which smooth
coadmissible representations are dual to smooth admissible representations.

\begin{prp}[{\cite[Proposition C.5, Lemma C.26]{Emlgc}}]
	Suppose that $\Gamma$ has an open profinite subgroup of pro-order prime
	to $p$. Let $X$ be a smooth admissible representation of $\Gamma$ over
	$A$ that is torsion-free over $\cO$. We give $X$ the $\fm_A$-adic
	topology. We put
	\[
	\widetilde{X}_{\mathrm{cont}} =
	\bigl\{
	\phi \in \widetilde{X} \bigm|
	\text{$\phi$ is continuous}
	\bigr\}.
	\]
	Then $\widetilde X_{\mathrm{cont}}$ is stable under the action of
	$\Gamma$ on $\widetilde X$ and is a smooth coadmissible representation
	of $\Gamma$ over $A$. Moreover, 
	$X\mapsto\widetilde X_{\mathrm{cont}}$ defines a contravariant equivalence
	between the category of smooth admissible representations of $\Gamma$
	over $A$ that are torsion-free over $\cO$ and the category of smooth
	coadmissible representations of $\Gamma$ over $A$.
\end{prp}

\end{document}